\documentclass[11pt]{amsart}

\usepackage{amssymb}
\usepackage[mathscr]{eucal}
\usepackage{graphicx}

\usepackage[letterpaper,textwidth=360pt,textheight=615pt,centering]{geometry}
\numberwithin{equation}{section}

\theoremstyle{plain}
\newtheorem{theorem}{Theorem}[section]
\newtheorem{fact}[theorem]{Fact}
\newtheorem{lemma}[theorem]{Lemma}
\newtheorem{proposition}[theorem]{Proposition}
\newtheorem{corollary}[theorem]{Corollary}

\theoremstyle{remark}
\newtheorem{definition}[theorem]{Definition}

\makeatletter
\newcommand{\lettertheoremlabel}[2]{\begingroup\def\@currentlabel{#1}\label{#2}\endgroup}
\makeatother

\newcommand{\mb}[1]{\boldsymbol{#1}}
\newcommand{\mc}[1]{\mathcal{#1}}
\newcommand{\pt}[1]{\text{\rm #1}}
\newcommand{\inner}[2]{\langle #1,#2\rangle}
\newcommand{\R}{\mathbb{R}}
\newcommand{\C}{\mathbb{C}}
\newcommand{\Z}{\mathbb{Z}}
\newcommand{\T}{\mathbb{T}}
\newcommand{\PP}{\mathscr{P}}
\newcommand{\NN}{\mathscr{N}}
\newcommand{\II}{\mathcal{I}}
\DeclareMathOperator{\Ad}{Ad}
\DeclareMathOperator{\SO}{SO}
\DeclareMathOperator{\SU}{SU}
\DeclareMathOperator{\lk}{lk}

\title[]{Rigidity of the Clifford tori as immersed surfaces in the 3-sphere}

\author{Kazuyuki~Enomoto}
\address[Enomoto]{Tokyo University of Science, Kagurazaka, Shinjuku-ku,
Tokyo 162-8601, Japan}
\email{enomoto\_kazuyuki@rs.tus.ac.jp}

\author{Yoshihisa~Kitagawa}
\address[Kitagawa]{Department of Mathematics, Utsunomiya University,
Mine-machi, Utsunomiya 321-8505, Japan}
\email{kitagawayoshihisa019@gmail.com}

\author{Masaaki Umehara}
\address[Umehara]{Department of Mathematical and Computing Sciences,
Institute of Science Tokyo,
2-12-1-W8-34, O-okayama Meguro-ku,
Tokyo 152-8552 Japan}
\email{umehara@c.titech.ac.jp}


\thanks{The third author was partially supported by a
Grant-in-Aid for Scientific Research (B) (JP21H00981) from the
Japan Society for the Promotion of Science.}

\begin{document}
\begin{abstract}
We prove that every isometric immersion of a Clifford torus into the unit \(3\)-sphere is congruent to its standard inclusion. This follows from our solution of the extrinsic diameter conjecture, which asserts that the image of every immersed flat torus in the unit \(3\)-sphere contains a pair of antipodal points. Using linking numbers, we show that the image of the product map associated with frame-lifts of two closed
regular spherical curves contains a pair of antipodal points. The result holds without any separation condition on the geodesic curvatures of the two curves.
\end{abstract}
\maketitle

\section[Introduction]{Introduction}\label{sec0}
Hilbert proved that the hyperbolic plane has no isometric
immersion into Euclidean $3$-space.
For the unit $3$-sphere $S^3$ in $\R^4$, the following similar
results are known:

\begin{fact}[cf. {\cite[Chapter 7]{Sp2}}]
There exist no complete immersed surfaces in
$S^3$ with constant Gaussian curvature
$G\in (-\infty,1)\setminus \{0\}$.
Moreover, the only complete
immersed surface with constant Gaussian curvature $G\ge 1$
in $S^3$ is a totally umbilic round sphere.
\end{fact}

The case of zero Gaussian curvature is special.
There are many compact immersed flat
surfaces in $S^3$ without boundary,
which are all diffeomorphic to a torus
(that is, the Klein bottle does
not appear, see \cite{Ki1}),
and are called {\it flat tori} in $S^3$.

\medskip
We briefly recall the history of flat tori in $S^3$:
Bianchi \cite{B} gave a local expression for
flat surfaces in $S^3$ $($see also Spivak \cite{Sp}$)$.
Later, Sasaki \cite{Sa} and Cecil \cite{C}
investigated complete flat surfaces in $S^3$.
In 1975,
Yau \cite{Y} posed the question ``Classify the flat tori in $S^3$''.
Pinkall \cite{P} constructed flat tori as inverse images
of closed regular curves in $S^2$ under the Hopf fibration.
The resulting flat tori are called {\it Hopf tori}.
When Pinkall gave the construction, the only known examples
of flat tori were Hopf tori.
After that, the first author \cite{E} and Weiner \cite{Wei2} gave
constructions of flat tori using Gauss maps, while the second
author \cite{Ki1} used the Hopf fibration.
Further results on flat tori were obtained in
\cite{AGM, DS, EKW, EKU,Ki2, Ki3, Ki5, Ki6, KU, LMP, R}.

\medskip
In this paper, we use Kitagawa's representation (given in \cite{Ki1})
by the Hopf fibration.
Write $\T:=\R/\Z$ and $\T^2:=\T\times\T$ for the parameter
circle and torus, and let
\begin{equation}\label{eq:p}
p:\R\to\T
\end{equation}
be the quotient map.
Typical examples of flat tori
are the Clifford tori in $S^3$
$$
\mc T^2_\theta:=\biggl\{(z,w)\in \C^2\,;\, |z|=\cos \theta,\quad
|w|=\sin \theta \biggr\},
$$
where $0 < \theta < \pi/2$.
Let $\iota_\theta:\T^2\to S^3$ be the standard parametrization
of $\mc T^2_\theta$ given by
\[
 \iota_\theta(p(s),p(t))
 =(\cos\theta\,e^{2\pi\mathrm{i}s},
   \sin\theta\,e^{2\pi\mathrm{i}t}),
 \qquad s,t\in\R.
\]
We denote by $ds^2_\theta$ the induced metric on $\T^2$.
Theorem~\ref{thm:A} answers the open problem on the rigidity
of Clifford tori under isometric immersions
(cf. \cite{EKW} and \cite[Question~1]{KU}):

\medskip
\noindent
{\bf Theorem A.}\lettertheoremlabel{A}{thm:A}
{\it For every isometric immersion $\mb{F}_\theta:(\T^2,ds^2_\theta)
\to S^3$, there exists an isometry $T$ of $S^3$ such that
$\mb{F}_\theta =T\circ \iota_\theta$.}

\medskip
Here, $\circ$ denotes the composition of maps.
Every immersed flat torus with nonconstant mean curvature
admits a non-trivial isometric deformation in $S^3$
(see \cite{Ki5}).
Thus the rigidity stated in Theorem~\ref{thm:A} is specific
to Clifford tori amongst immersed flat tori in $S^3$.
As noted in \cite[Theorem~2]{EKW}, Theorem~\ref{thm:A} follows from
the diameter statement in Theorem~\ref{thm:B}:

\medskip
\noindent
{\bf Theorem B.}\lettertheoremlabel{B}{thm:B}
{\it The extrinsic diameter of an immersed
flat torus $\mb{F}$ in $S^3$ is equal to $\pi$,
that is, there is an antipodal pair of points in $S^3$ lying on
the torus.}

\medskip
Theorem~\ref{thm:B} for embedded flat tori was proved in
\cite{Ki3} and by Dadok and Sha \cite{DS}.
Every asymptotic curve on an immersed flat torus is a
simple closed curve in the domain of the immersion
(cf. \cite{Ki3}). We fix a pair $(\alpha_1,\alpha_2)$ of
asymptotic curves passing through the same base point on the torus.
Let
\begin{equation}\label{eq:pi221}
\pi:S^3\to S^2
\end{equation}
be the Hopf fibration, where $S^2$
is the set of unit imaginary quaternions (see \eqref{eq:AD} below).
The pair $(\alpha_1,\alpha_2)$ induces a pair of closed regular
curves $(\gamma_1,\gamma_2)$ on $S^2$ through \eqref{eq:pi221}.
Theorem B has already been proved under either
of the following additional assumptions:
\begin{itemize}
\item $\mb{F}$ is immersed and its mean curvature function does not
change sign (cf. \cite{KU}),
\item $\mb{F}$ induces $(\gamma_1,\gamma_2)$
satisfying a certain topological condition
 (cf. \cite{EKU}).
\end{itemize}
On the other hand, if the flat surface is not an immersion, but admits
 wave-front singularities,
its extrinsic diameter can be less than $\pi$
(cf. \cite{KU}).

There are three cases for immersed flat tori in $S^3$:
\begin{enumerate}
\item[(i)] $\II(\gamma_1)=\II(\gamma_2)=1$,
\item[(ii)] $\big\{\II(\gamma_1),\II(\gamma_2)\big\}=\{0,1\}$,
\item[(iii)] $\II(\gamma_1)=\II(\gamma_2)=0$,
\end{enumerate}
where $\II$ denotes the invariant
for closed regular curves in $S^2$
taking values in $\{0,1\}$ such that $\II(\gamma)=0$
(resp. $\II(\gamma)=1$) if $\gamma$ is regularly homotopic to
the figure-eight curve (resp. a circle).
For the classification into cases (i)--(iii), we take each
$\gamma_i$ over its least positive period.
Theorem~\ref{thm:B} trivially holds in cases (i) and (ii), since
$\II(\gamma)=1$ implies that
a pair of antipodal points is contained in the
image of the lift $\tilde{\mb{c}}$ of $\gamma$  (see \eqref{eq:monodromy} below).
Moreover, embedded flat tori belong to case (i)
as shown in \cite{Ki3} and \cite{DS}.
Thus, to prove Theorem~\ref{thm:B}, we only need to
consider case (iii).

\medskip
Throughout this paper, we regard $S^3$ as the group of unit quaternions,
which is isomorphic to $\SU(2)$ as a Lie group.
We identify $\R^3$ with the space of imaginary quaternions.
Let $\mb{e}_1,\mb{e}_2,\mb{e}_3$ be the standard
orthonormal basis, so that $\mb{e}_1\mb{e}_2=\mb{e}_3$ and its cyclic
analogues hold. The adjoint representation gives the double covering
\begin{equation}\label{eq:AD0}
 \Ad:S^3\ni \mb{q} \mapsto (\mb{q}\mb{e}_1\mb{q}^{-1},\mb{q}\mb{e}_2\mb{q}^{-1},
\mb{q}\mb{e}_3\mb{q}^{-1})\in \SO(3).
\end{equation}
In particular, for the Hopf fibration \eqref{eq:pi221},
we have
\begin{equation}\label{eq:AD}
\pi(\mb{q})=\mb{q}\mb{e}_3\mb{q}^{-1}= \Ad(\mb{q})\mb{e}_3.
\end{equation}
We orient $S^3$ by the left-invariant frame
$(\mb{e}_1,\mb{e}_2,\mb{e}_3)$.
Left and right translations, as well as the antipodal map,
preserve this orientation.
For a closed regular curve $\gamma:\T\to S^2$, set
\begin{equation}\label{eq:frame}
 \mb e_\gamma:=\frac{\gamma'}{|\gamma'|},\qquad
 E_\gamma:=(\mb e_\gamma,\gamma\times\mb e_\gamma,\gamma)\in\SO(3),
\end{equation}
where $\gamma':=d\gamma/dt$ and
$\mb{a}\times\mb{b}$ denotes the standard cross product
of $\mb{a},\mb{b}\in\mathbb{R}^3$.
Under the identification of $\mathbb{R}^3$ with the space of purely imaginary
quaternions, this cross product is the imaginary part of
the quaternionic product $\mb{a}\mb{b}$.
We call $E_\gamma$ the \emph{frame} of $\gamma$.

By \eqref{eq:AD0} and \eqref{eq:frame},
there exists $\tilde {\mb{c}}:\R\to S^3$ such that
\[
 \Ad(\tilde{\mb{c}}(t))=E_\gamma\circ p(t).
\]
We call $\tilde{\mb{c}}$ a {\it lift} of $\gamma$ for now.
Applying this equality
to $\mb{e}_1,\mb{e}_2,\mb{e}_3$,
we obtain
\begin{equation}\label{eq:c}
\Ad(\tilde {\mb{c}})\mb{e}_1=\mb e_\gamma\circ p, \,\,
\Ad(\tilde {\mb{c}})\mb{e}_2=(\gamma\circ p)\times (\mb e_\gamma\circ p),\,\,
\Ad(\tilde {\mb{c}})\mb{e}_3=\gamma\circ p.
\end{equation}
Since $E_\gamma$ is $1$-periodic, the lifts
$t\mapsto\tilde{\mb{c}}(t+1)$ and $t\mapsto\tilde{\mb{c}}(t)$
differ by a constant sign, which is invariant under regular
homotopy of $\gamma$. The frame of a great circle in $S^2$
makes one full rotation, so the sign is $-1$.
On the other hand, the frame of a figure-eight curve
is null-homotopic
in $\SO(3)$, so the sign is $+1$. Hence

\begin{equation}\label{eq:monodromy}
 \tilde{\mb{c}}(t+1)=(-1)^{\II(\gamma)}\tilde{\mb{c}}(t),
 \qquad \II(\gamma)\in\{0,1\}
\end{equation}
for each $t\in \R$.
\begin{definition}
If $\tilde{\mb{c}}$ is $1$-periodic, it induces a map
\[
 \mb{c}:\T\to S^3.
\]
We call this map a \emph{frame-lift} of the original curve
$\gamma:\T\to S^2$
$($we remark that $-\mb{c}$ is also a frame-lift$)$.
\end{definition}

By \eqref{eq:monodromy}, $\gamma$ admits a frame-lift
if and only if $\II(\gamma)=0$.
For the quaternionic description of spherical curves,
see Arnold \cite{Arnold1995}.
The topology of knots and links associated with lifts of spherical
curves is studied by Hayano and Ito \cite{HI}.
These works inspired the ideas underlying the arguments in this paper.
By \cite[(2.5)]{EKU}, it holds that
\begin{equation}\label{eq:frame-ode}
 \tilde {\mb{c}}^{-1}\tilde {\mb{c}}'=\frac{|\gamma'\circ p|}{2}
(\mb{e}_2+(\kappa\circ p)\mb{e}_3),
\end{equation}
where $\kappa$ is the geodesic curvature of $\gamma$ given by
\[
 \kappa:=\frac{\det(\gamma,\gamma',\gamma'')}{|\gamma'|^3}.
\]
Equation~\eqref{eq:frame-ode} shows that every frame-lift is regular.

\medskip
Let $\gamma_i:\T\to S^2$ $(i=1,2)$ be closed regular  curves,
and choose lifts $\tilde{\mb{c}}_i:\R\to S^3$ of them.
We define
\begin{equation}\label{eq:product}
 \tilde{\mb{F}}_{\gamma_1,\gamma_2}:\R^2\ni(s,t)
 \mapsto\tilde{\mb{c}}_1(s)\tilde{\mb{c}}_2(t)^{-1}\in S^3,
\end{equation}
and call it the {\it flat map} associated with $\gamma_1$ and $\gamma_2$.
By \eqref{eq:monodromy}, this map is $2$-periodic in each variable.
If $\II(\gamma_1)=\II(\gamma_2)=0$, then
$\tilde{\mb{F}}_{\gamma_1,\gamma_2}$ is $1$-periodic in each
variable and hence defines the following map on $\T^2$:
\[
 \mb{F}_{\gamma_1,\gamma_2}:\T^2\ni(\sigma,\tau)
 \mapsto\mb{c}_1(\sigma)\mb{c}_2(\tau)^{-1}\in S^3.
\]
Then we have
\[
 \tilde{\mb{F}}_{\gamma_1,\gamma_2}(s,t)
 =\mb{F}_{\gamma_1,\gamma_2}(p(s),p(t))
 \qquad (s,t\in\R).
\]
The singular set of the map $\tilde{\mb{F}}_{\gamma_1,\gamma_2}$ is
\[
\{(s,t)\in\R^2\,;\, \kappa_1\circ p(s)=\kappa_2\circ p(t)\},
\]
where $p$ is the projection given in
\eqref{eq:p}, and
$\kappa_1$ and $\kappa_2$ are
the geodesic curvatures of $\gamma_1$ and $\gamma_2$, respectively.

\begin{definition}
A pair $(\gamma_1,\gamma_2)$ of closed regular  curves on $S^2$
is said to be {\it admissible}
if the geodesic curvatures $\kappa_1$ and $\kappa_2$ satisfy
\begin{equation}\label{eq:curvature-separation}
 \min_{\sigma\in\T}\kappa_1(\sigma)>\max_{\tau\in\T}\kappa_2(\tau).
\end{equation}
\end{definition}

The following fact explains the second author's
representation formula (cf. \cite{Ki1}):

\begin{fact}\label{fact:K}
If $(\gamma_1,\gamma_2)$ is an admissible pair, then
$\tilde{\mb{F}}_{\gamma_1,\gamma_2}$ is a doubly periodic immersion
whose Gaussian curvature vanishes identically.
Conversely, the image of every immersed flat torus in $S^3$
is congruent to $\tilde{\mb{F}}_{\gamma_1,\gamma_2}(\R^2)$
for a suitable admissible pair $(\gamma_1,\gamma_2)$.
\end{fact}

The second author \cite{Ki3} previously used linking numbers to prove
that every embedded flat torus in $S^3$ is invariant under the antipodal map.
Using a linking number argument,
we will prove the following statement, where we do not need to assume the
curvature condition \eqref{eq:curvature-separation}:

\medskip
\noindent
{\bf Theorem~C.}\lettertheoremlabel{C}{thm:C}
{\it
Let $\gamma_i:\T\to S^2$ $(i=1,2)$ be closed regular  curves
with $\II(\gamma_i)=0$, and choose their frame-lifts
$\mb{c}_i:\T\to S^3$. Then the image of the flat map
$\mb{F}_{\gamma_1,\gamma_2}$
contains an antipodal pair, that is, there exists a point
$\mb p\in S^3$ such that $\{\mb p,-\mb p\}
\subset \mb{F}_{\gamma_1,\gamma_2}(\T^2)$.
}

\medskip
Theorem~\ref{thm:B} follows from Theorem~\ref{thm:C} and Fact~\ref{fact:K}.
In fact,
by \eqref{eq:monodromy},
if $\II(\gamma_1)=1$ (resp. $\II(\gamma_2)=1$), then
\[
\tilde{\mb{F}}_{\gamma_1,\gamma_2}(s+1,t)
=-\tilde{\mb{F}}_{\gamma_1,\gamma_2}(s,t)
\qquad (\text{resp. }
\tilde{\mb{F}}_{\gamma_1,\gamma_2}(s,t+1)
=-\tilde{\mb{F}}_{\gamma_1,\gamma_2}(s,t)).
\]
So we may assume that
$\II(\gamma_1)=\II(\gamma_2)=0$, and
Theorem~\ref{thm:C} gives an
antipodal pair in the image of $\mb{F}_{\gamma_1,\gamma_2}$.

\medskip
We now give a reformulation of Theorem~\ref{thm:C} in terms of
bi-tangents (see Corollary \ref{cor:526}).
For real numbers $a<b\le a+1$, let
$$
[a,b]_T
$$
denote
the interval $[a,b]$ mapped to $\T=\R/\Z$, with the direction
from $a$ to $b$. When $b=a+1$,
we count $a$ and $b$ as separate endpoints,
although both map to the same point of $\T$.

\begin{figure}[htbp]

\begin{center}
        \includegraphics[height=1.7cm]{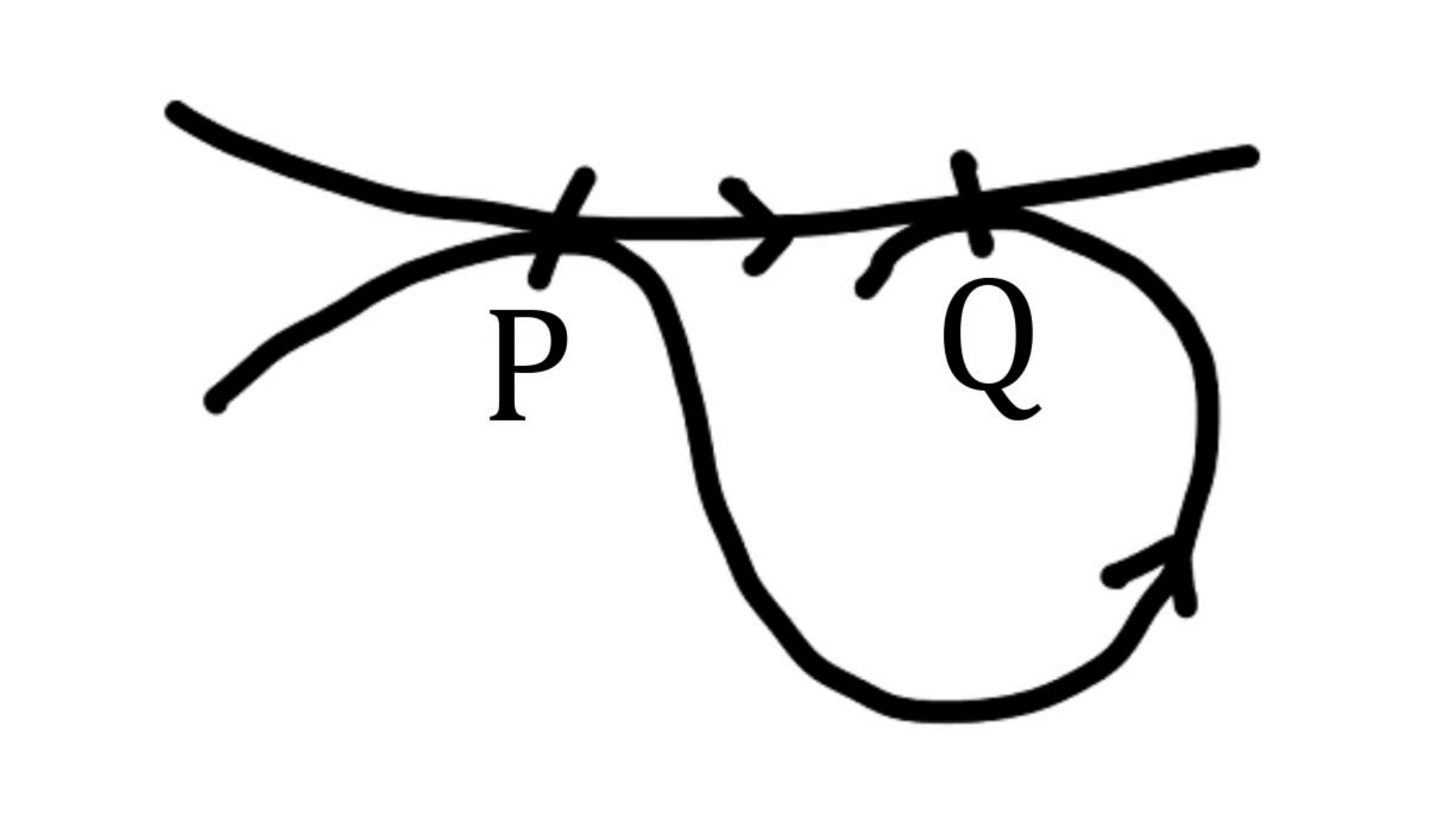}\qquad
        \includegraphics[height=1.5cm]{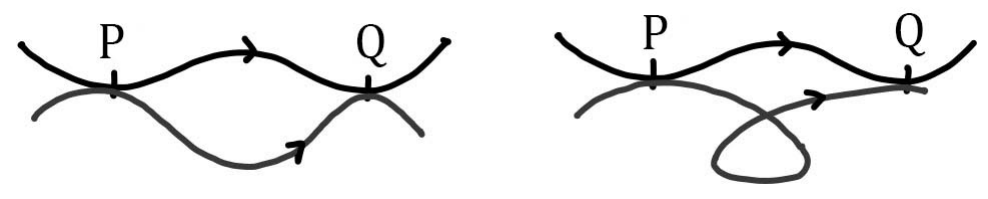}
\caption{A non-admissible bi-tangent (left),
an admissible bi-tangent of the first kind (center)
and an admissible bi-tangent of
the second kind (right) } \label{Fig:bi-tangents}
\end{center}
\end{figure}

\begin{definition}\label{def:481}
Given closed regular curves $\gamma_i:\T\to S^2$ $(i=1,2)$, choose
representatives $a_i,b_i$ with $0<b_i-a_i\le1$ such that
\begin{equation}\label{eq:AB}
 \pt{P}:=\gamma_1(a_1)=\gamma_2(a_2),\qquad
 \pt{Q}:=\gamma_1(b_1)=\gamma_2(b_2).
\end{equation}
The pair $(\pt{P},\pt{Q})$ in \eqref{eq:AB},
with the chosen parameters $a_i,b_i$, is a
\emph{bi-tangent} for $(\gamma_1,\gamma_2)$
if the tangent line of $\gamma_1$ at $a_1$
agrees with the tangent line of $\gamma_2$ at $a_2$, and
the tangent lines also agree at $b_1,b_2$. The bi-tangent is
\emph{admissible} if the oriented tangent directions also agree
at $a_1,a_2$ and at $b_1,b_2$ (Figure~\ref{Fig:bi-tangents}).
\end{definition}

In this definition,
the endpoints of each arc are specified by $a_i<b_i$.
Their images $\pt{P}$ and $\pt{Q}$ may be the same point of $S^2$.
For example, an arc with $b_i=a_i+1$ runs once around $\T$.
An arc may also start at a self-intersection point of $\gamma_i$
and return to the same point before completing a full period.
Even when $\pt{P}=\pt{Q}$, we can compare the tangents of $\gamma_1$
and $\gamma_2$ at the starting parameters $a_1$ and $a_2$,
and again at the ending parameters $b_1$ and $b_2$.

\begin{definition}\label{def:bitangent-kind}
An admissible bi-tangent is of the \emph{first kind} if the arcs
$\gamma_i|_{[a_i,b_i]_T}$ are regularly homotopic with their
endpoint positions and oriented tangent directions fixed.
If no regular homotopy with the stated endpoint conditions exists,
the admissible bi-tangent is of the \emph{second kind}.
\end{definition}

We recall the following reduction of the diameter problem
to bi-tangents (cf. \cite{EKU}).
The curvature condition \eqref{eq:curvature-separation}
is not used in this reduction.

\begin{fact}\label{fact:bitangent-equivalence}
Let $\gamma_i:\T\to S^2$ $(i=1,2)$ be closed regular curves
with $\II(\gamma_i)=0$.
The image of $\mb{F}_{\gamma_1,\gamma_2}$ contains an antipodal pair
if and only if there exists an orientation-preserving isometry $T$
of $S^2$ such that $(T\circ\gamma_1,\gamma_2)$ has an admissible
bi-tangent of the second kind.
\end{fact}

The authors used this reduction of the diameter problem
to bi-tangents in \cite{EKU}.
J.~L.~Weiner also noted the reduction
in a private communication to the first author.
In particular, Fact~\ref{fact:bitangent-equivalence},
together with Theorem~\ref{thm:C},
gives the following purely topological property
of pairs of closed regular curves on $S^2$:

\begin{corollary}\label{cor:526}
Let $\gamma_i:\T\to S^2$ $(i=1,2)$ be closed regular  curves
with $\II(\gamma_i)=0$.
Then
there exists an orientation-preserving isometry $T$
of $S^2$ such that $(T\circ\gamma_1,\gamma_2)$ has an admissible
bi-tangent of the second kind.
\end{corollary}

\medskip
The frame-lifts in $S^3$ allow us to use linking numbers to prove
this corollary without assuming the curvature condition
\eqref{eq:curvature-separation}.

The paper is organized as follows.
Section~\ref{sec:frames} recalls the fundamentals of frame-lifts
and proves a key proposition
(Proposition~\ref{lem:negative})
used in the proof of Theorem~\ref{thm:C}.
Section~\ref{sec:linking} expresses the formula
(cf. \eqref{eq:Kit})
which
counts the change in linking number
via a signed count of crossings.
The formula
with the key assertion 
(cf. Proposition \ref{lem:negative}) in Section 2
yields the strict inequality
$L_\gamma(\pi)>L_\gamma(2\pi)$
in Proposition~\ref{lem:half-turn}.
Section 4 uses this inequality to prove Theorem C,
first for generic curves and then for arbitrary closed regular curves
by approximation.

\section{Spherical curves and their frame-lifts}\label{sec:frames}

For a closed regular curve $\gamma$ on $S^2$ with $\II(\gamma)=0$,
we use its frame-lift to define a characteristic angle
at each crossing.
These angles distinguish two types of crossings, and we show
that at least one crossing is of negative type.

\subsection[Double points and frame-lifts]{Double points and frame-lifts}

A closed regular  spherical curve is called \emph{generic} if
all its self-intersections are transverse double points.
Each such self-intersection is called a {\it crossing} of $\gamma$.
A generic curve $\gamma$ has finitely many crossings,
and $\II(\gamma)=0$ if
and only if the number $\#\gamma$ of crossings is odd \cite[(2.13)]{EKU}.
From now on, we fix
a generic curve $\gamma:\T\to S^2$ satisfying $\II(\gamma)=0$, and let $\mb{c}$ be
its frame-lift.

\begin{lemma}\label{lem:knot}
The frame-lift $\mb{c}:\T\to S^3$ of $\gamma$
is an embedding, and its image
\begin{equation}\label{eq:K0}
K:=\mb{c}(\T)
\end{equation}
 satisfies
$K\cap(-K)=\varnothing$ and $K\cap(K\mb e_3)=\varnothing$.
\end{lemma}

\begin{proof}
For distinct $u,v\in\T$, the equality
$E_\gamma(u)=E_\gamma(v)$ would give a crossing of $\gamma$
with equal tangent
directions, contrary to the genericity of $\gamma$.
Thus, $E_\gamma$ is
injective, and so $\mb{c}$ is an embedding.
If
$\mb{c}(u)=-\mb{c}(v)$, then $u\ne v$ and
$E_\gamma(u)=E_\gamma(v)$, which is impossible.
Hence $K\cap(-K)=\varnothing$.

We now suppose that $K\cap(K\mb e_3)\ne \varnothing$.
Then there exist $u,v\in \T$ satisfying
$\mb{c}(u)=\mb{c}(v)\mb e_3$.
By \eqref{eq:c}, we have
\begin{align*}
\mb e_\gamma(u)&=
\Ad({\mb{c}}(u))\mb{e}_1
=\Ad({\mb{c}}(v)\mb{e}_3)\mb{e}_1
=\Ad({\mb{c}}(v))(\mb{e}_3 \mb{e}_1(\mb{e}_3)^{-1})\\
&=\Ad({\mb{c}}(v))(\mb{e}_2(-\mb{e}_3))
=-\Ad({\mb{c}}(v))(\mb{e}_1)
=-\mb e_\gamma(v).
\end{align*}
Since $\mb e_3\ne1$ as quaternions, we have $u\ne v$. Moreover,
$(\mb{x}:=)\gamma(u)=\gamma(v)$ because $\Ad(\mb e_3)$ fixes $\mb e_3$.
The opposite tangent directions at the crossing $\mb{x}$
contradict the genericity
of $\gamma$.
\end{proof}

Since $S^3$ can be regarded as a Lie group, 
we can consider its exponential map.
For $\theta\in\R$, set
\begin{equation}\label{eq:rb}
 \mb{r}^{}_\theta:=\exp(\theta \mb{e}_3/2)=\cos(\theta/2)+\sin(\theta/2)\mb{e}_3\in S^3.
\end{equation}
Then
\begin{equation}\label{eq:rb0}
\mb{r}^{}_{2\pi}=-1,\qquad  \mb{r}^{}_{\pi}=\mb e_3, \qquad
\mb{r}^{}_{\theta+4\pi}=\mb{r}^{}_\theta.
\end{equation}
Since right
multiplication by $\mb{r}^{}_\theta$ preserves the projection
$\pi:S^3\to S^2$ given in \eqref{eq:AD}, we have
\begin{equation}\label{eq:539}
\pi(\mb{c}\mb{r}^{}_\theta)=\pi(\mb{c})\qquad (\theta\in \R).
\end{equation}
In particular,
at a crossing $\mb{x}:=\gamma(u)=\gamma(v)$
of $\gamma$, it holds that
$$
\mb{c}(u)^{-1}\mb{c}(v)=\mb{r}^{}_\alpha\qquad (\alpha\in\R/4\pi\Z).
$$
Hence, by interchanging $u$ and $v$ if necessary, we may assume that
$\alpha_{\mb{x}}:=\alpha$ satisfies
\begin{equation}\label{eq:alpha}
 \mb{c}(v)=\mb{c}(u)\mb{r}^{}_{\alpha_{\mb{x}}}\qquad
 (0<\alpha_{\mb{x}}<2\pi).
\end{equation}

Regarding this, we give the following:

\begin{definition}\label{def:alpha}
For each crossing $\mb{x}$ of $\gamma$, we can assign a
unique triple $(u,v,\alpha_{\mb{x}})$ satisfying
\eqref{eq:alpha}.
We call $(u,v,\alpha_{\mb{x}})$ and $\alpha_{\mb{x}}$
the {\it $\mb{x}$-triplet} of $\gamma$
and the {\it characteristic angle} at $\mb{x}$, respectively.
\end{definition}

The following assertion is important:

\begin{lemma}\label{lem:pi}
For each crossing $\mb x$ of $\gamma$, the  characteristic angle
$\alpha_{\mb{x}}$ cannot be equal to $\pi$.
\end{lemma}

\begin{proof}
Since $\mb{r}^{}_{\pi}=\mb e_3$,
the fact
$K\cap(K\mb e_3)=\varnothing$
given in
Lemma \ref{lem:knot} implies the statement.
\end{proof}

\begin{definition}\label{def:types}
The sets of positive-type and negative-type crossings of $\gamma$ are
defined by
\[
 \PP_\gamma=\{\mb{x}:0<\alpha_{\mb{x}}<\pi\},\qquad
 \NN_\gamma=\{\mb{x}:\pi<\alpha_{\mb{x}}<2\pi\}.
\]
\end{definition}

By Lemma \ref{lem:pi}, the set $\mc C_\gamma$ of crossings
of $\gamma$ can be written as
$$
\mc C_\gamma=\PP_\gamma\cup \NN_\gamma.
$$
For each $\mb x\in \mc C_\gamma$,
using
the $\mb{x}$-triplet
 $(u,v,\alpha_{\mb{x}})$,
we set
$$
\theta_{\mb{x}}:=\arccos\inner{\mb e_\gamma(u)}{\mb e_\gamma(v)}\in(0,\pi),
$$
which is called
the {\it crossing angle} at $\mb{x}$,
where $\inner{\,}{\,}$ is the canonical inner product on $\R^3$,
viewed as the space of imaginary quaternions.
The crossing angle $\theta_{\mb{x}}$ measures the angle between
the unit tangent vectors of the two branches of $\gamma$ at
$\mb{x}$ whereas the characteristic angle $\alpha_{\mb{x}}$ carries
additional information. The following lemma describes the
relation between the two angles:

\begin{lemma}
For each $\mb{x}\in \mc C_\gamma$, the
crossing angle at $\mb{x}$ satisfies
\begin{equation}\label{eq:theta}
 \theta_{\mb{x}}=\begin{cases}
  \alpha_{\mb{x}},&\mb{x}\in\PP_\gamma,\\
  2\pi-\alpha_{\mb{x}},&\mb{x}\in\NN_\gamma.
 \end{cases}
\end{equation}
\end{lemma}

\begin{proof}
We let
 $(u,v,\alpha_{\mb{x}})$
be the
$\mb{x}$-triplet.
By \eqref{eq:rb}, it holds that
$$
\Ad(\mb{r}^{}_\theta)\mb e_1=\cos \theta \mb e_1+\sin \theta \mb e_2
\qquad (\theta\in \R).
$$
Using this and \eqref{eq:alpha}, we have
\begin{align*}
\mb e_\gamma(v)&=\Ad(\mb c(v))\mb e_1
=\Ad(\mb c(u))\circ \Ad(\mb r_{\alpha_{\mb x}})\mb e_1 \\
&=\Ad(\mb c(u))(\cos \alpha_{\mb x}\, \mb e_1+\sin \alpha_{\mb x} \,\mb e_2)\\
&=\cos \alpha_{\mb x} \,\mb e_\gamma(u)+\sin \alpha_{\mb x}\,
(\gamma(u)\times \mb e_\gamma(u)),
\end{align*}
which implies the statement.
\end{proof}

\begin{figure}[htbp]
\begin{center}
        \includegraphics[width=\linewidth]{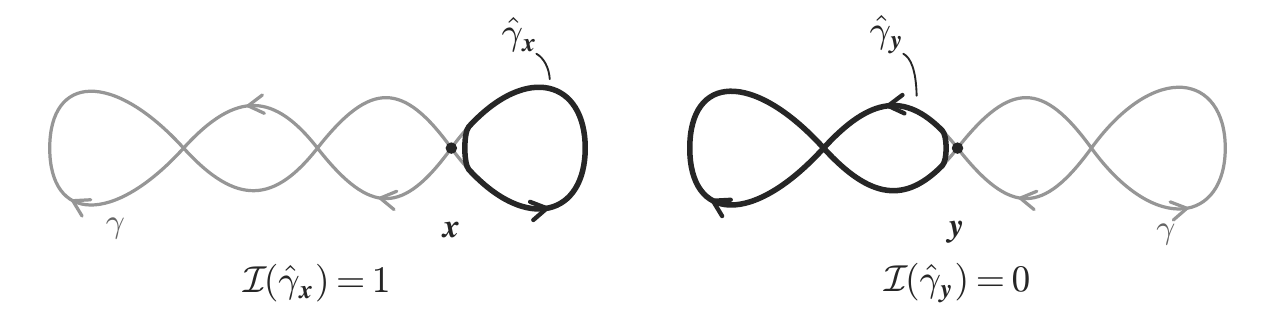}
\caption{
A negative-type crossing $\mb{x}$ (left) and a
positive-type crossing $\mb{y}$ (right)
} \label{Fig:xy}
\end{center}
\end{figure}

Figure~\ref{Fig:xy} shows two examples
of positive-type and negative-type crossings.

Let
 $(u,v,\alpha_{\mb{x}})$
be the $\mb{x}$-triplet.
Let $[u,v]_T$ be an interval in $\T$ from $u$ to $v$, and let
$\nu_{\mb{x}}\,(<\#\gamma)$ be a non-negative integer which
counts the crossings of $\gamma$ whose two inverse images lie in
$(u,v)$, that is,
$\nu_{\mb{x}}$ is the number of crossings of
the closed curve $\gamma|_{[u,v]_T}$ except for $\mb x$.

\begin{lemma}\label{eq:angle-crossing-parity}
Fix $\mb x\in \mc C_\gamma$.
Then $\mb x$ belongs to
$\PP_\gamma$ $($resp. $\NN_\gamma)$
if and only if $\nu_{\mb{x}}$ is odd $($resp. even$)$.
\end{lemma}

\begin{proof}
We  round the corner of $\gamma([u,v]_T)$ at $\mb x$
and obtain a generic curve denoted by $\widehat\gamma_{\mb{x}}$
(see Figure~\ref{Fig:xy}).
By the definition of $\nu_{\mb{x}}$,
the closed
curve $\widehat\gamma_{\mb{x}}$ has $\nu_{\mb{x}}$ crossings, so
$$
\II(\widehat\gamma_{\mb{x}})\equiv \nu_{\mb{x}}+1\pmod2.
$$
Let $\delta\in(-\pi,\pi)$ be the signed angle
from the tangent $\mb e_\gamma(u)$
to the tangent $\mb e_\gamma(v)$, so that
$\delta\equiv\alpha_{\mb{x}}\pmod{2\pi}$.
By the meaning of the invariant $\mc I(\widehat\gamma_{\mb{x}})$
and the definition of $\delta$,
we have (cf. Figure \ref{Fig:xy})
\begin{equation}\label{eq:rounded-lift}
\mb{c}(v)\mb{r}_{-\delta}=(-1)^{\nu_{\mb{x}}+1}\mb{c}(u).
\end{equation}
By \eqref{eq:alpha}, the left-hand side of
\eqref{eq:rounded-lift} is
$\mb{c}(u)\mb{r}_{\alpha_{\mb{x}}-\delta}$.
If $0<\alpha_{\mb{x}}<\pi$, then
$\alpha_{\mb{x}}-\delta=0$, so the lift returns to $\mb{c}(u)$
and $\nu_{\mb{x}}$ is odd.
If $\pi<\alpha_{\mb{x}}<2\pi$, then
$\alpha_{\mb{x}}-\delta=2\pi$.
Since $\mb{r}_{2\pi}=-1$, the lift ends at $-\mb{c}(u)$
and $\nu_{\mb{x}}$ is even.
\end{proof}

\subsection{Shells on generic curves and a key proposition}

In this subsection, we prepare a proposition needed for
Theorem~\ref{thm:C}.
The proof of the proposition
uses a simple closed arc called a \emph{shell}.
In \cite{EKU}, we used such an arc to prove a special case of
Theorem~B. We begin by recalling the definition of a shell.

\begin{figure}[htb]
 \begin{center}
\includegraphics[height=2.2cm]{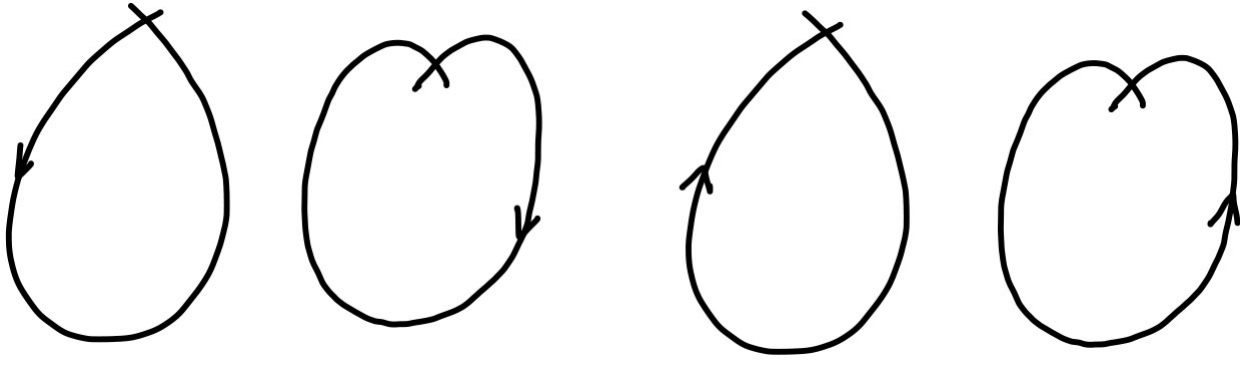}\quad
\includegraphics[height=2.5cm]{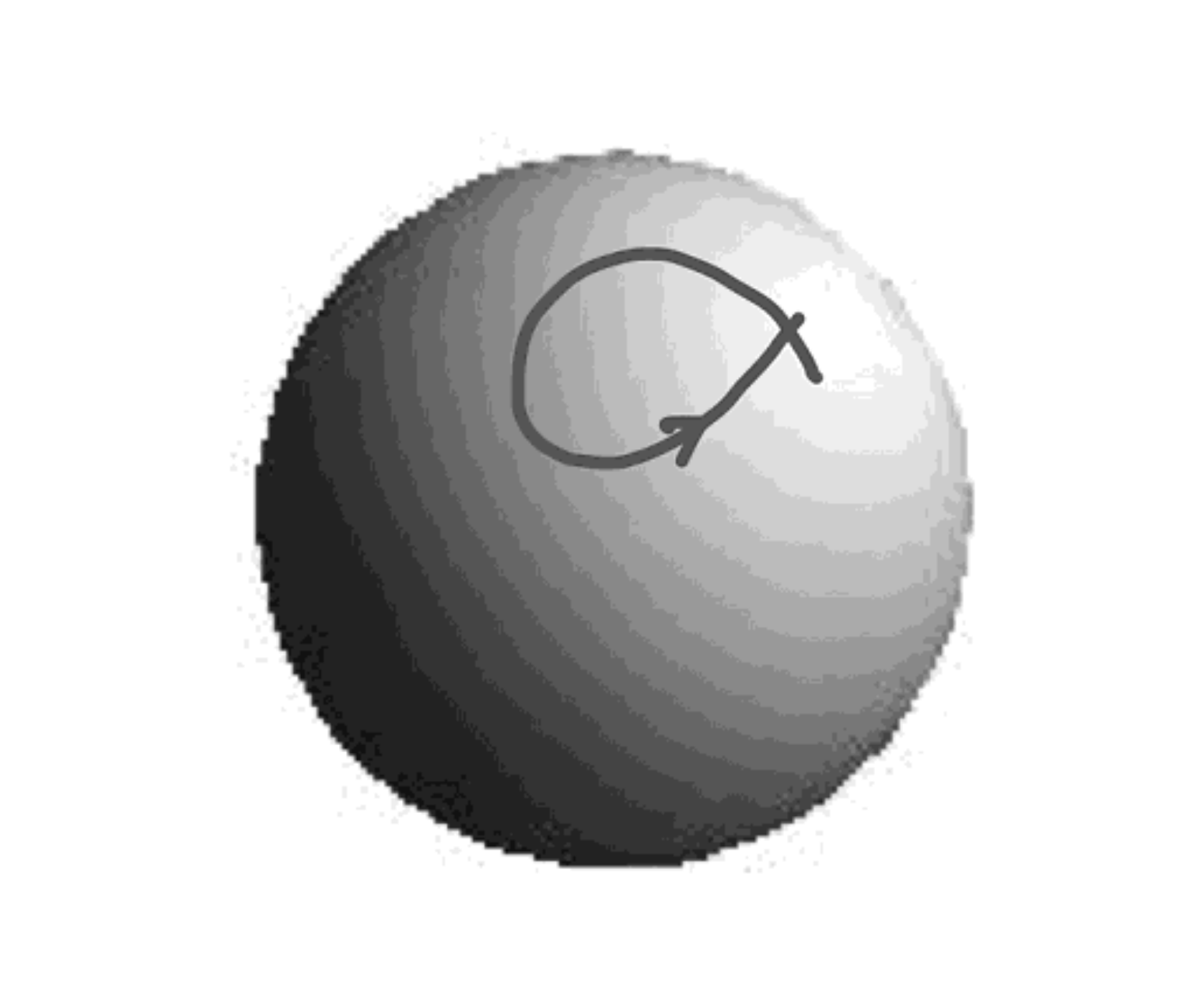}
\caption{Positive shells (left two figures),
 negative shells (center two figures) and a
positive shell on the unit sphere $S^2$ (right)}
\label{p-shells}
\end{center}
\end{figure}
In this paper, by the left-hand side of a regular curve
on $S^2$, we mean the region that locally lies to the left of
the curve when the sphere is viewed from
the outside in $\mathbb{R}^3$
(see the rightmost picture in Figure~\ref{p-shells}).

\begin{definition}\label{def:shell}
We fix a generic curve $\gamma$ on $S^2$.
Then a subarc $\mc A:=\gamma|_{[a,b]_T}$
is called
a {\it shell} $($of $\gamma)$ if it satisfies the following:
\begin{itemize}
\item $\gamma([a,b)_T)$ has no self-intersections,
\item $\gamma(a)=\gamma(b)$.
\end{itemize}
The point $\gamma(a)=\gamma(b)$ is called the {\it node}
of the shell (the notion of \lq shell\rq\ was
introduced by the third author \cite{U}).
By definition, the image of $\mc A$ separates $S^2$
into two domains $\Delta$ and
$\Delta':=S^2\setminus \overline{\Delta}$,
where $\overline{\Delta}$ denotes the closure of $\Delta$.
We call the domain lying on the
left-hand side of $\mc A$
the {\it interior domain} of $\mc A$.
A shell is said to be {\it positive} (resp. {\it negative})
if the angle $\theta$ at the node with respect to
the interior domain of $\mc A$ is less than $\pi$
(resp. greater  than $\pi$).
\end{definition}

\begin{proposition}\label{lem:negative}
Every generic curve $\gamma$ with $\II(\gamma)=0$
has a negative-type crossing.
\end{proposition}

\begin{proof}
Since $\II(\gamma)=0$, the number $\#\gamma$ of crossings is
odd. Among all parameter intervals joining two distinct preimages
of a crossing, choose one of least length. The corresponding
subarc is a shell $\mc A$. Let $\mb{x}$ be its node.
If $\mc A$ is a positive shell, then $\widehat\gamma_{\mb{x}}$ is
obtained by rounding the corner of $\mc A$ at $\mb{x}$.
The resulting curve is simple, so $\#\widehat\gamma_{\mb{x}}=0$.
By Lemma~\ref{eq:angle-crossing-parity}, $\mb{x}$ is a
negative-type crossing.

Suppose now that $\mc A$ is a negative shell. Then
$\widehat\gamma_{\mb{x}}$ is obtained by rounding the complementary
arc of $\gamma$ at $\mb{x}$. Round the corner of $\mc A$ as well,
so that the two rounded curves are disjoint near $\mb{x}$.
The rounded shell is a simple closed curve and separates $S^2$
into two components. Hence $\widehat\gamma_{\mb{x}}$ crosses it an
even number $m$ of times. Since
\[
  \#\gamma=1+m+\#\widehat\gamma_{\mb{x}}
\]
and $\#\gamma$ is odd, $\#\widehat\gamma_{\mb{x}}$ is even.
Lemma~\ref{eq:angle-crossing-parity} again shows that $\mb{x}$
is a negative-type crossing.
\end{proof}

\section{Linking numbers and crossing counts}\label{sec:linking}

Let $\gamma$ be a generic curve with $\II(\gamma)=0$,
and let $\mb{c}$ be a frame-lift of $\gamma$.
We prove a strict inequality \(L_\gamma(\pi)>L_\gamma(2\pi)\)
which plays a key role in the proof of
Theorem~\ref{thm:C}.

Orient $K(=\mb{c}(\T))$ by its parameter, and orient its
antipodal image $-K$ by $u\mapsto-\mb{c}(u)$.
For an oriented knot $A$, write $[A]$ for the corresponding
oriented one-cycle. For disjoint oriented knots $A,B\subset S^3$,
we use the convention
\[
 \lk(A,B):=S\mathbin{\cdot}B,\qquad \partial S=[A],
\]
where $S\mathbin{\cdot}B$ is the algebraic intersection number.
At a transverse intersection, the sign is determined by an
oriented basis of $S$ followed by the oriented tangent of $B$.
We use symmetry and isotopy invariance of linking number;
see \cite{Rolfsen1976}.
Denote by
$$
K\mb{r}^{}_\theta
$$
 the right translation of $K$
with respect to quaternionic multiplication.
By \eqref{eq:rb0}, we have
$$
K\mb{r}^{}_{2\pi}=-K,\qquad K\mb{r}^{}_\pi=K\mb e_3.
$$
We then set
\begin{equation}\label{eq:linking-L}
 L_\gamma(\theta):=\lk(K\mb{r}^{}_\theta,K)
\end{equation}
whenever the two knots are disjoint.

Since $K\mb{r}^{}_{2\pi}=-K$, Lemma~\ref{lem:knot} and
symmetry of linking number give
\begin{equation}\label{eq:minus}
 L_\gamma(2\pi)=\lk(K,-K).
\end{equation}

\subsection[The crossing-count formula]{The crossing-count formula}

We first determine for which values of $\theta$ the knots
$K\mb{r}^{}_\theta$ and $K$ meet.

\begin{lemma}\label{lem:linking-exceptional}
For $0<\theta<2\pi$, the linking number $L_\gamma(\theta)$
is undefined if and only if
$\theta=\alpha_{\mb{x}}$ for some $\mb{x}\in\mc C_\gamma$.
\end{lemma}

\begin{proof}
The linking number is undefined precisely when there exist
$u,v\in\T$ such that
\[
 \mb{c}(u)\mb{r}^{}_\theta=\mb{c}(v).
\]
Since $0<\theta<2\pi$, we have $\mb{r}_\theta\ne1$ and
hence $u\ne v$.
Applying the projection
as in \eqref{eq:pi221}
gives
$$
\gamma(u)=\gamma(v)=:\mb{x}\in\mc C_\gamma.
$$
Thus $(u,v,\theta)$ is the $\mb{x}$-triplet, and
$\theta=\alpha_{\mb{x}}$.
Conversely, the defining identity \eqref{eq:alpha} of an
$\mb{x}$-triplet gives an intersection whenever
$\theta=\alpha_{\mb{x}}$.
\end{proof}

The next proposition expresses the change in linking number
as a signed count of crossings, using the sets
$\PP_\gamma$ and $\NN_\gamma$ from Definition~\ref{def:types}.

\begin{proposition}\label{prop:counts0}
For $0<\theta<2\pi$ such that $L_\gamma(\theta)$ is defined,
we have
\begin{equation}\label{eq:Kit}
 L_\gamma(2\pi)-L_\gamma(\theta)
=\#\{\mb{x}\in\PP_\gamma\,;\,\alpha_{\mb{x}}>\theta\}
-\#\{\mb{x}\in\NN_\gamma\,;\,\alpha_{\mb{x}}>\theta\}.
\end{equation}
\end{proposition}

\begin{proof}
Consider the annulus swept out by the translated knots:
\[
 H:[\theta,2\pi]\times\T\ni (t,u)\mapsto \mb{c}(u)\mb{r}^{}_t\in S^3.
\]
Since $\pi\circ H(t,u)=\gamma(u)$, we have
\[
 d\pi(H_t)=\mb 0,\qquad d\pi(H_u)=\gamma'(u)\ne \mb 0,
 \qquad H_t=\tfrac12\mb{c}(u)\mb{r}^{}_t\mb{e}_3\ne \mb 0.
\]
Thus $H$ is an immersion.
Orient
the parameter annulus
$[\theta,2\pi]\times\mathbb T$
so that
$(\tfrac{\partial}{\partial t},\tfrac{\partial}{\partial u})$
is a positive frame, and let $C_H$ be the resulting
oriented two-chain. Its boundary is
\[
 \partial C_H=[K\mb{r}^{}_{2\pi}]-[K\mb{r}^{}_\theta].
\]
Choose oriented Seifert surfaces $S_\theta$ and $S_{2\pi}$
for $K\mb{r}^{}_\theta$ and $K\mb{r}^{}_{2\pi}$, respectively,
transverse to $K$.
The chain $Z:=S_\theta+C_H-S_{2\pi}$ is a two-cycle in $S^3$.
Since $H_2(S^3;\mathbb{Z})=0$, its algebraic intersection
number with $K$ vanishes. Hence
\[
 C_H\mathbin{\cdot}K
=S_{2\pi}\mathbin{\cdot}K-S_\theta\mathbin{\cdot}K
=L_\gamma(2\pi)-L_\gamma(\theta).
\]

It remains to count the intersections with their signs.
An intersection occurs when
$\mb{c}(u)\mb{r}^{}_t=\mb{c}(v)$.
The boundary of $C_H$ is disjoint from $K$, so
$\theta<t<2\pi$. By the $\mb{x}$-triplet characterization
in the preceding proof, each crossing $\mb{x}$ with $\alpha_{\mb{x}}>\theta$ and
$\mb{x}$-triplet $(u,v,\alpha_{\mb{x}})$ gives the point
$(\alpha_{\mb{x}},u)\in H^{-1}(K)$, with
$H(\alpha_{\mb{x}},u)=\mb{c}(v)$. Every point of $H^{-1}(K)$
arises in this way from a unique crossing.

\begin{figure}[htbp]
\centering
\includegraphics[height=4cm]{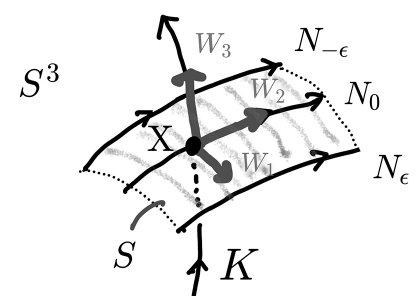}
\caption{
The three vectors $W_1:=H_t(t,u)$, $W_2:=H_u(t,u)$,
and $W_3:=\mb{c}'(v)$ at $\pt{X}:=\mb{c}(v)$, where
$S:=H([t-\epsilon,t+\epsilon]\times\T)$,
$N_{\pm\epsilon}:=K\mb r^{}_{t\pm\epsilon}$,
and $N_0:=K\mb r^{}_t$.
}
\label{Fig:intersection-frame}
\end{figure}

At an intersection $H(t,u)=\mb{c}(v)$, the differential
of left translation by $\mb{c}(v)^{-1}$ sends the ordered
triple of tangent vectors
(see Figure~\ref{Fig:intersection-frame})
\[
 (H_t(t,u),H_u(t,u),\mb{c}'(v))
\]
to the following ordered triple in $T_1S^3$:
\begin{equation}\label{eq:3}
 \frac{\mb{e}_3}{2},\quad
 \frac{|\gamma'(u)|}{2}
 \bigl(\sin t\,\mb{e}_1+\cos t\,\mb{e}_2
       +\kappa(u)\mb{e}_3\bigr),\quad
 \frac{|\gamma'(v)|}{2}
 \bigl(\mb{e}_2+\kappa(v)\mb{e}_3\bigr).
\end{equation}
In fact, using
$\mb{c}(v)=\mb{c}(u)\mb{r}_t$
and \eqref{eq:frame-ode}, we obtain
\begin{align*}
 \mb{c}(v)^{-1}H_t(t,u)
 &=\mb{r}_t^{-1}\mb{c}(u)^{-1}
   \left(\frac12\mb{c}(u)\mb{r}_t\mb{e}_3\right)
=\frac{\mb{e}_3}{2}, \\
 \mb{c}(v)^{-1}H_u(t,u)
 &=\mb{r}_t^{-1}\mb{c}(u)^{-1}
   \mb{c}'(u)\mb{r}_t\\
 &=\frac{|\gamma'(u)|}{2}\,
   \mb{r}_t^{-1}
   \bigl(\mb{e}_2+\kappa(u)\mb{e}_3\bigr)\mb{r}_t\\
 &=\frac{|\gamma'(u)|}{2}
   \bigl(\sin t\,\mb{e}_1+\cos t\,\mb{e}_2
         +\kappa(u)\mb{e}_3\bigr),
\end{align*}
and
\[
 \mb{c}(v)^{-1}\mb{c}'(v)
 =\frac{|\gamma'(v)|}{2}
   \bigl(\mb{e}_2+\kappa(v)\mb{e}_3\bigr).
\]
Here we have used
\[
 \mb{r}_t^{-1}\mb{e}_2\mb{r}_t
 =\sin t\,\mb{e}_1+\cos t\,\mb{e}_2,
 \qquad
 \mb{r}_t^{-1}\mb{e}_3\mb{r}_t=\mb{e}_3.
\]
The determinant of the three vectors in
\eqref{eq:3}
is
\begin{equation}\label{eq:8}
 \frac{|\gamma'(u)|\,|\gamma'(v)|}{8}\sin t.
\end{equation}
By Lemma~\ref{lem:pi}, no characteristic angle equals $\pi$,
so all these intersections are transverse.
The sign of the value given by \eqref{eq:8}
is positive for a crossing in $\PP_\gamma$
and negative for a crossing in $\NN_\gamma$.
Thus, the local intersection number corresponding to $\mb{x}$
is $+1$ if $\mb{x}\in\PP_\gamma$
and $-1$ if $\mb{x}\in\NN_\gamma$.
Summing these local intersection numbers proves the formula.
\end{proof}

For the curve in Figure~\ref{Fig:xy}, only the middle crossing
$\mb y$ is of positive type.
Thus the positive term in \eqref{eq:Kit} equals $1$ for
$0<\theta<\theta_{\mb y}$.
At $\theta=\pi$, the two negative-type crossings give
$L_\gamma(\pi)-L_\gamma(2\pi)=2$.

\subsection[Linking numbers at $\theta=\pi$]{Linking numbers at $\theta=\pi$}

The following inequality will play a crucial role:

\begin{proposition}\label{lem:half-turn}
Both $K\mb{r}^{}_\pi$ and $-K\mb{r}^{}_\pi$ are disjoint
from $-K$, and
$$
 \lk(-K\mb{r}^{}_\pi,-K)
=\lk(K\mb{r}^{}_\pi,-K)
=L_\gamma(2\pi)+\#\NN_\gamma
 >L_\gamma(2\pi).
$$
\end{proposition}

\begin{proof}
Lemma~\ref{lem:knot}
with \eqref{eq:rb0}
implies that $K\mb{r}_\pi$ and $K$ are disjoint. The antipodal map
sends the pair $(K\mb{r}_\pi,K)$ to $(-K\mb{r}_\pi,-K)$.
It preserves the orientation of $S^3$, so
\[
 \lk(-K\mb{r}_\pi,-K)=\lk(K\mb{r}_\pi,K)=L_\gamma(\pi).
\]

Since $\mb{r}_\pi^{-1}=-\mb{r}_\pi$, right multiplication
by $\mb{r}_\pi^{-1}$ sends $(K\mb{r}_\pi,-K)$ to
$(K,K\mb{r}_\pi)$. Thus $K\mb{r}_\pi$ and $-K$ are disjoint.
Right multiplication preserves the orientation of $S^3$, and
the symmetry of the linking number gives
\[
 \lk(K\mb{r}_\pi,-K)=\lk(K,K\mb{r}_\pi)=L_\gamma(\pi).
\]

Applying Proposition~\ref{prop:counts0} with $\theta=\pi$,
we obtain
$L_\gamma(\pi)-L_\gamma(2\pi)=\#\NN_\gamma$.
By Proposition~\ref{lem:negative}, we have $\#\NN_\gamma>0$.
Hence
\[
 L_\gamma(\pi)=L_\gamma(2\pi)+\#\NN_\gamma>L_\gamma(2\pi).
\]
\end{proof}

\section{Proof of Theorem~\ref{thm:C}}\label{sec:product-proof}

Let $\gamma_i:\T\to S^2$ $(i=1,2)$ be closed regular  curves
with $\II(\gamma_i)=0$, and choose their frame-lifts
$\mb{c}_i:\T\to S^3$. These frame-lifts induce the flat map
$\mb{F}_{\gamma_1,\gamma_2}$.

\begin{proof}[Proof of Theorem~\ref{thm:C}]
Throughout the proof, we regard the flat map as
\[
 \mb{F}(:=\mb{F}_{\gamma_1,\gamma_2}):
\T^2\ni (\sigma,\tau) \mapsto \mb{c}_1(\sigma)\mb{c}_2(\tau)^{-1}\in
S^3.
\]
First suppose that $\gamma_1$ and $\gamma_2$ are generic.
Set $K_i=\mb{c}_i(\T)$ ($i=1,2$), with the orientations induced by
their parametrizations.
By Lemma~\ref{lem:knot}, each $K_i$ is a knot disjoint
from its antipodal image.
Assume, for a contradiction, that $\mb{F}(\T^2)$ contains
no antipodal pair.

\smallskip
\noindent\emph{Step 1:}
Let $\theta_M\in(0,\pi)$ be the largest crossing angle
among all crossings of $\gamma_1$ and $\gamma_2$ on $S^2$.
Each curve has finitely many crossings and, by
Proposition~\ref{lem:negative}, has at least one crossing.
Thus $\theta_M$ exists.

Interchanging the curves replaces
$\mb{F}(\sigma,\tau)$ by $\mb{F}(\tau,\sigma)^{-1}$.
Since inversion preserves antipodal pairs, we may assume
that a crossing $\mb{x}_M$ with crossing angle $\theta_M$
lies on $\gamma_1$.
Let $(u,v,\alpha_{\mb{x}_M})$ be the $\mb{x}_M$-triplet.
Thus $u,v\in\T$ are distinct and satisfy
\[
 \gamma_1(u)=\gamma_1(v)=\mb{x}_M,
 \qquad
 \mb{c}_1(v)=\mb{c}_1(u)\mb{r}^{}_{\alpha_{\mb{x}_M}}.
\]
Choose real numbers $s_0<s_1<s_0+1$ such that (cf. \eqref{eq:p})
\[
 (p(s_0),p(s_1))=
 \begin{cases}
  (v,u),& \text{if } \mb{x}_M\in\PP_{\gamma_1},\\
  (u,v),& \text{if } \mb{x}_M\in\NN_{\gamma_1}.
 \end{cases}
\]
Such representatives $s_0$ and $s_1$ exist because $u\ne v$.
By \eqref{eq:alpha} and \eqref{eq:theta}, we can write
\[
 \tilde{\mb{c}}_1(s_1)^{-1}
 \tilde{\mb{c}}_1(s_0)
 =\epsilon\mb{r}^{}_{\theta_M},
 \qquad
 \epsilon=
 \begin{cases}
  1,& \text{if } \mb{x}_M\in\PP_{\gamma_1},\\
  -1,&\text{if } \mb{x}_M\in\NN_{\gamma_1}.
 \end{cases}
\]
Indeed, in the first case, the left-hand side is
$\mb{r}^{}_{\alpha_{\mb{x}_M}}=\mb{r}^{}_{\theta_M}$,
whereas, in the second case, it is
\[
 \mb{r}^{}_{-\alpha_{\mb{x}_M}}
 =\mb{r}^{}_{\theta_M-2\pi}
 =-\mb{r}^{}_{\theta_M}.
\]

\smallskip
\noindent\emph{Step 2:}
Define the path
\begin{equation}\label{eq:return}
 \mb{a}:[s_0,s_1]\ni s \mapsto \tilde{\mb{c}}_1(s_1)^{-1}
 \tilde{\mb{c}}_1(s)\in S^3
\end{equation}
whose endpoints are
\begin{equation}\label{eq:return-initial}
 \mb{a}(s_0)=\epsilon\mb{r}^{}_{\theta_M},
 \qquad
 \mb{a}(s_1)=1.
\end{equation}
For every $s\in[s_0,s_1]$, the knots
$K_2\mb{a}(s)$ and $-K_2$ are disjoint.
Indeed, if they intersected, there would exist
$\xi,\eta\in\T$ such that
$
 \mb{c}_2(\xi)\mb{a}(s)=-\mb{c}_2(\eta).
$
Using \eqref{eq:return}, we obtain
\begin{equation}\label{eq:antipodal-identity}
 \tilde{\mb{c}}_1(s)\mb{c}_2(\eta)^{-1}
 =-\tilde{\mb{c}}_1(s_1)\mb{c}_2(\xi)^{-1}.
\end{equation}
Since $\tilde{\mb{c}}_1=\mb{c}_1\circ p$ (cf.
\eqref{eq:p}), this means
\[
 \mb{F}(p(s),\eta)
 =-\mb{F}(p(s_1),\xi),
\]
contrary to the assumption that $\mb{F}(\T^2)$ contains
no antipodal pair.

Parametrize $K_2\mb{a}(s)$ by
$\xi\mapsto\mb{c}_2(\xi)\mb{a}(s)$ and use the induced orientation.
The knots $K_2\mb{a}(s)$ and $-K_2$ remain disjoint throughout
the deformation, so $\lk(K_2\mb{a}(s),-K_2)$ is constant
on $[s_0,s_1]$.
Using \eqref{eq:return-initial} and \eqref{eq:minus},
we obtain
\begin{equation}\label{eq:link-constant}
 \lk(\epsilon K_2\mb{r}^{}_{\theta_M},-K_2)
 =\lk(K_2,-K_2)
 =L_{\gamma_2}(2\pi).
\end{equation}

\smallskip
\noindent\emph{Step 3:}
We claim that $\epsilon K_2\mb{r}^{}_\theta$ and $-K_2$
remain disjoint for $\theta_M\le\theta\le\pi$.
Disjointness at $\theta=\theta_M$ follows from Step~2,
and disjointness at $\theta=\pi$ follows from
Proposition~\ref{lem:half-turn}.
Suppose that an intersection occurs for some
$\theta_M<\theta<\pi$.
Then there exist $\xi,\eta\in\T$ such that
\begin{equation}\label{eq:1250}
 \epsilon\mb{c}_2(\xi)\mb{r}^{}_\theta
 =-\mb{c}_2(\eta).
\end{equation}
By \eqref{eq:AD} and \eqref{eq:539}, we have
$\pi(-\mb{q})=\pi(\mb{q})$ and
$\pi(\mb{q}\mb{r}_\theta)=\pi(\mb{q})$ for every $\mb{q}\in S^3$.
Thus, applying $\pi$ to both sides of 
\eqref{eq:1250}, we obtain
$\gamma_2(\xi)=\gamma_2(\eta)$.
If $\xi=\eta$, then
$\epsilon\mb{c}_2(\xi)\mb{r}_\theta=-\mb{c}_2(\xi)$.
Multiplying both sides on the left by $\mb{c}_2(\xi)^{-1}$
gives $\mb{r}_\theta=-\epsilon$.
By \eqref{eq:rb}, comparing the $\mb{e}_3$ components of this equality
gives $\sin(\theta/2)=0$. This contradicts $0<\theta<\pi$.
Hence $\xi\ne\eta$, and
$\mb{y}:=\gamma_2(\xi)=\gamma_2(\eta)$ is a crossing
of $\gamma_2$.
If $\epsilon=-1$, then
\[
 \mb{c}_2(\eta)=\mb{c}_2(\xi)\mb{r}^{}_\theta,
\]
so $(\xi,\eta,\theta)$ is the $\mb{y}$-triplet.
If $\epsilon=1$, then
\[
 \mb{c}_2(\xi)
 =-\mb{c}_2(\eta)\mb{r}^{}_{-\theta}
 =\mb{c}_2(\eta)\mb{r}^{}_{2\pi-\theta},
\]
so $(\eta,\xi,2\pi-\theta)$ is the $\mb{y}$-triplet.
In either case, \eqref{eq:theta} shows that the crossing
angle at $\mb{y}$ is $\theta>\theta_M$, contradicting
the maximality of $\theta_M$.

Consequently,
$\lk(\epsilon K_2\mb{r}^{}_\theta,-K_2)$ is constant
on $[\theta_M,\pi]$.
By \eqref{eq:link-constant}, we have
\[
 \lk(\epsilon K_2\mb{r}^{}_\pi,-K_2)
 =L_{\gamma_2}(2\pi).
\]
Proposition~\ref{lem:half-turn} gives the strict inequality
\[
 \lk(\epsilon K_2\mb{r}^{}_\pi,-K_2)
 =L_{\gamma_2}(2\pi)+\#\NN_{\gamma_2}
 >L_{\gamma_2}(2\pi).
\]
The strict inequality contradicts the preceding equality.
Hence the theorem holds for generic curves.

\smallskip
\noindent\emph{Step 4:}
Now let $\gamma_i:\T\to S^2$ $(i=1,2)$ be arbitrary
closed regular  curves satisfying $\II(\gamma_i)=0$,
with the given frame-lifts $\mb{c}_i:\T\to S^3$.
Choose generic curves
$\gamma_{i,n}:\T\to S^2$ converging to $\gamma_i$ in $C^2$.
Such approximations exist by transversality, and
regularity is preserved by sufficiently small
$C^1$ perturbations.

By \eqref{eq:frame}, the maps
$E_{\gamma_{i,n}}:\T\to\SO(3)$ converge to
$E_{\gamma_i}$ in $C^1$.
Hence
\[
 A_{i,n}:=E_{\gamma_i}^{-1}E_{\gamma_{i,n}}
 :\T\to\SO(3)
\]
converges uniformly on $\T$ to the constant map whose value is the identity matrix.

Choose a neighborhood $U$ of the identity matrix $I$
in $\SO(3)$ and a smooth local inverse
$\rho:U\to S^3$ of $\Ad$ such that $\rho(I)=1$.
For sufficiently large $n$, the maps $A_{i,n}$ take
values in $U$.
We set
\[
 \mb{h}_{i,n}:=\rho\circ A_{i,n}:\T\to S^3,
 \qquad
 \mb{c}_{i,n}:=\mb{c}_i\mb{h}_{i,n}:\T\to S^3.
\]
Then $\mb{h}_{i,n}$ converges to $1(\in S^3)$ uniformly on $\T$,
and
\[
 \Ad(\mb{c}_{i,n})
 =\Ad(\mb{c}_i)\Ad(\mb{h}_{i,n})
 =E_{\gamma_i}A_{i,n}
 =E_{\gamma_{i,n}}.
\]
Thus $\mb{c}_{i,n}$ is a frame-lift of
$\gamma_{i,n}$, and in particular $\II(\gamma_{i,n})=0$.
Moreover, $\mb{c}_{i,n}$ converges uniformly to $\mb{c}_i$ on $\T$.
The maps
\[
 \mb{F}_n:\T^2\ni (\sigma,\tau)\mapsto \mb{c}_{1,n}(\sigma)\mb{c}_{2,n}(\tau)^{-1} \in
S^3
\]
therefore converge uniformly to $\mb{F}$.
By the generic case, there exist $\mb z_n,\, \mb w_n\in\T^2$ such that
$
 \mb{F}_n(\mb z_n)=-\mb{F}_n(\mb w_n).
$
By compactness of $\T^2\times\T^2$, after passing to
a subsequence we may assume that
$(\mb z_n,\mb w_n)\to(\mb z,\mb w)$.
Uniform convergence and continuity of $\mb{F}$ then give
$
 \mb{F}(\mb z)=-\mb{F}(\mb w).
$
Hence $\mb{F}(\T^2)$ contains an antipodal pair,
completing the proof.
\end{proof}

\section*{AI methodology}
ChatGPT (OpenAI) was used to assist with language editing,
bibliographic checks, and checks of mathematical consistency.
The authors take full responsibility for the manuscript.

\end{document}